\documentclass[11pt,reqno]{amsart}

\usepackage[utf8]{inputenc}
\usepackage[T1]{fontenc}
\usepackage{amsmath,amssymb,amsthm,amsfonts}
\usepackage{mathtools}
\usepackage{enumitem}
\usepackage[margin=1in]{geometry}
\usepackage[colorlinks=true,linkcolor=blue,citecolor=blue,urlcolor=blue]{hyperref}

\newtheorem{theorem}{Theorem}[section]
\newtheorem{lemma}[theorem]{Lemma}
\newtheorem{proposition}[theorem]{Proposition}
\newtheorem{corollary}[theorem]{Corollary}
\theoremstyle{definition}

\theoremstyle{remark}
\newtheorem{remark}[theorem]{Remark}

\numberwithin{equation}{section}

\newcommand{\Z}{\mathbb{Z}}
\newcommand{\R}{\mathbb{R}}

\newcommand{\PS}{p_{\mathrm{S}}}
\newcommand{\PC}{p_{\mathrm{C}}}
\newcommand{\norm}[1]{\left\lVert #1 \right\rVert}
\newcommand{\dd}{\mathrm{d}}

\title[A Quantitative Liouville Theorem for the Discrete Lane--Emden Equation]{A Quantitative Liouville Theorem Beyond the Serrin Exponent for the Discrete Lane--Emden Equation on $\Z^d$}

\author{Weiqi Guan}
\address{School of Mathematical Sciences, Fudan University, Shanghai 200433, China}
\email{wqguan24@m.fudan.edu.cn}


\begin{document}

\begin{abstract}
We study nonnegative entire solutions of the Lane--Emden equation $-\Delta u=u^p$ on the integer lattice graph $\Z^d$, $d\geq3$. We establish an explicit nonexistence interval beyond the Serrin exponent whose length is of order $d^{-1}$ as the dimension tends to infinity. The proof combines a nonlinear scale iteration on thin annuli with a heat-semigroup estimate at a dimension-dependent intrinsic time. We also determine the exact leading-order asymptotics of the interval length as $d\to\infty$.
\end{abstract}
\maketitle

\section{Introduction and main results}
Let $d\geq3$ and consider the discrete Lane--Emden equation
\begin{equation}\label{eq:LE}
 -\Delta u=u^p\quad\text{on }\Z^d,\qquad u\geq0,\quad p>1,
\end{equation}
where $\Delta$ denotes the unnormalized graph Laplacian on the $d$-dimensional integer lattice graph $\Z^d$, whose precise definitions and notation are given in Section~\ref{sec:prelim}. The Serrin and Sobolev critical exponents, in the convention of \eqref{eq:LE}, are
\[
 \PS=\frac{d}{d-2},\qquad \PC=\frac{d+2}{d-2}.
\]

In the Euclidean setting $\R^d$, the Lane--Emden equation $-\Delta u=u^p$ has been extensively studied and serves as a prototype for semilinear elliptic equations. The classical Liouville theorem of Gidas and Spruck \cite{GS} rules out nontrivial nonnegative entire solutions in the Sobolev subcritical range $1<p<\PC$, while positive entire solutions at the critical exponent $p=\PC$ were classified by Caffarelli, Gidas and Spruck \cite{CGS} and Chen and Li \cite{CL}. For the corresponding differential inequality $-\Delta u\geq u^p$, the sharp nonexistence threshold is given by the Serrin exponent $\PS$; see the classical works of Gidas \cite{Gi} and Serrin and Zou \cite{SZ}. We also refer to Farina \cite{Fa} for classification results concerning stable and finite Morse index solutions. On complete Riemannian manifolds, Grigor'yan and Sun \cite{GSun} established sharp volume growth criteria for the nonexistence of nontrivial nonnegative supersolutions of $-\Delta u\geq u^p$, recovering the Serrin-type nonexistence theorem.

Over the past decade, nonlinear elliptic equations and inequalities on graphs have attracted considerable attention; see, for instance, Grigor'yan, Lin and Yang \cite{GLY} and the monograph of Barlow \cite{Ba} for background on discrete analysis and heat kernels on graphs. In analogy with the results on Riemannian manifolds, Gu, Huang and Sun \cite{GHS} established sharp volume growth criteria for the nonexistence of positive solutions to the semilinear elliptic inequality $-\Delta u\geq u^p$ on infinite weighted graphs satisfying a suitable condition. In particular, their results imply that no nontrivial nonnegative supersolution exists on $\Z^d$ for $1<p\leq\PS$. Chen, Hua and Zhou \cite{CHZ} studied the Lane--Emden equation
$-\Delta u=Q(x)u^p$ on $\Z^d$ with a nonnegative Hardy-type
potential $Q$. In particular, they proved that no positive
solution exists for
\[
1<p\leq\frac{d-\alpha}{d-2},
\]
provided that $\alpha<2$ and
$\liminf_{|x|\to\infty}Q(x)|x|^\alpha>0$.
Taking $Q\equiv1$ and $\alpha=0$ recovers the nonexistence
result for \eqref{eq:LE} in the range $1<p\leq\PS$.

In the Sobolev supercritical range $p>\PC$, Hua and Li \cite{HL} proved the attainment of the optimal constants in discrete Sobolev inequalities, thereby establishing the existence of positive finite-energy solutions to \eqref{eq:LE}. Related developments in variational methods on lattice graphs include the discrete Schwarz rearrangement of Hajaiej, Han and Hua \cite{HHH} and the ground state results of Hua and Xu \cite{HX} for nonlinear equations with potentials. At the critical exponent $p=\PC$, He and Ji \cite{HJ} established the attainment of the optimal discrete Sobolev constant and consequently proved the existence of positive solutions to \eqref{eq:LE}. These existence and nonexistence results leave the intermediate range $\PS<p<\PC$ to be understood.

The lack of continuous scaling invariance and exact differential chain rules on a fixed lattice makes it difficult to transfer classical Euclidean Liouville arguments directly to the discrete setting. Very recently, Garay and Novoa \cite{GN} revealed a fundamental difference between the continuous and discrete Lane--Emden equations. They disproved a conjecture of Hua and Li by constructing positive entire solutions with decay $u(x)\asymp(1+|x|)^{2-d}$ for exponents sufficiently close to $\PC$ from below. On the other hand, they showed that, for every $d\geq3$, there exists $\delta_d>0$ such that no positive entire solution exists for $1<p<\PS+\delta_d$. Thus, both existence and nonexistence occur strictly between the Serrin and Sobolev exponents. However, their nonexistence proof relies on a qualitative compactness argument and provides neither an explicit value of $\delta_d$ nor information on its dependence on the dimension $d$.

The purpose of the present paper is to establish a quantitative extension of the nonexistence range beyond the Serrin exponent. More precisely, for every $d\geq3$, we obtain an explicit $\varepsilon_d>0$ such that no nontrivial nonnegative entire solution of \eqref{eq:LE} exists for $1<p\leq\PS+\varepsilon_d$. Moreover, we show that the improvement $\varepsilon_d$ has the same asymptotic order $d^{-1}$ as the full gap $\PC-\PS=2/(d-2)$ and determine its leading-order asymptotics as $d\to\infty$. 

The main idea of our proof is to establish complementary
upper and lower bounds for the scale-normalized quantity
\[
 \left(R^{-\beta}\sum_{x\in D_R(z)}u(x)^p\right)^{p-1},
 \qquad
 \beta=d-\frac{2p}{p-1},
\]
where $D_R(z)$ denotes the convex lattice region
introduced in Section~\ref{sec:mass}, with scaling exponent $\beta=d-\frac{2p}{p-1}$. For each integer $d\geq3$ and $c\in[0,1/2]$, set $p=1+\frac{2+c}{d-2}$, so that $p-\PS=\frac{c}{d-2}$, $p-1=\frac{2+c}{d-2}$, and $\beta=\frac{c(d-2)}{2+c}$. By a nonlinear scale iteration on thin annuli in Section~\ref{sec:mass}, every nonnegative solution of \eqref{eq:LE} satisfies, for all $z\in\Z^d$ and $R\geq1$,
\[
 \left(R^{-\beta}\sum_{x\in D_R(z)}u(x)^p\right)^{p-1}
 \leq
 \left(\frac{93}{3364}d\right)^{p}
 \left(e(2\sqrt{3}+1)\left(1+\frac{60}{d}\right)\right)^{d(p-1)}
 \left(\left(1+\frac{60}{d}\right)^{\beta}-1\right),
\]
whose right-hand side vanishes as $p\downarrow\PS$. Conversely, by the heat-semigroup estimate in Section~\ref{sec:heat}, every nontrivial nonnegative solution admits $z\in\Z^d$ and $R_0\geq1$ such that
\[
 \left(R_0^{-\beta}\sum_{x\in D_{R_0}(z)}u(x)^p\right)^{p-1}
 \geq
 \left(\frac{1}{2}\left(\frac{3}{4}\right)^{p}\right)^{p-1}
 \left(\frac{4}{\sqrt{\pi}}\right)^{d(p-1)}
 e^{-p}10^{-c}(p-1)^{-p},
\]
whose right-hand side stays bounded away from $0$ as $p\downarrow\PS$. Comparing these two bounds leads to the equation
\begin{equation}\label{eq:threshold}
 \left(1+\frac{60}{d}\right)^{\frac{c(d-2)}{2+c}}-1
 =
 \left(\frac{3364}{93ed(p-1)}\right)^{p}
 \left(\frac{1}{2}\left(\frac{3}{4}\right)^{p}\right)^{p-1}
 \left(\frac{4}{\sqrt{\pi}\,e(2\sqrt{3}+1)(1+60/d)}\right)^{d(p-1)}
 10^{-c}.
\end{equation}
As proved in Section~\ref{sec:comparison}, \eqref{eq:threshold} admits a unique root $c_d\in(0,1/2)$. Define
\begin{equation}\label{eq:eps}
 \varepsilon_d=\left(1-\frac{1}{d}\right)\frac{c_d}{d-2}.
\end{equation}
The factor $1-1/d$ ensures that the corresponding
parameter $c=(d-2)(p-\PS)$ remains strictly below
$c_d$ whenever $\PS\leq p\leq\PS+\varepsilon_d$.

\begin{theorem}\label{thm:general}
 Let $d\geq3$. If $u:\Z^d\to[0,\infty)$ solves \eqref{eq:LE} and
 \[
  1<p\leq\PS+\varepsilon_d,
 \]
 then $u\equiv0$. Moreover, $0<\varepsilon_d<\PC-\PS$ for every $d\geq3$, and
 \begin{equation}\label{eq:asymp}
  \varepsilon_d=\frac{c_{\infty}}{d}+O(d^{-2})\qquad\text{as }d\to\infty,
 \end{equation}
 where $c_{\infty}$ is the unique root in $(0,1/2)$ of
 \begin{equation}\label{eq:limit}
  e^{\frac{60c}{2+c}}-1
  =\frac{3364}{93e(2+c)}
   \left(\frac{4}{\sqrt{\pi}\,e(2\sqrt{3}+1)}\right)^{2+c}
   10^{-c}.
 \end{equation}
\end{theorem}

\begin{remark}
 The improvement $\varepsilon_d$ has order $d^{-1}$, matching the dimensional order of the gap $\PC-\PS=2/(d-2)$. The numerical constants in \eqref{eq:threshold} need not be optimal, and no structural assumptions beyond nonnegativity are required on the solution $u$.
\end{remark}

The remainder of the paper is organized as follows. In Section~\ref{sec:prelim}, we set up the integer lattice graph $\Z^d$, introduce the notation used throughout the paper, recall discrete summation by parts, and record elementary pointwise bounds for nonnegative solutions of \eqref{eq:LE}. In Section~\ref{sec:local}, we establish a preliminary local $\ell^p$ upper bound on lattice cubes in Lemma~\ref{lem:local} via a discrete cosine test function. This estimate ensures the boundedness of the scale-normalized quantities arising in the subsequent iteration argument. In Section~\ref{sec:mass}, we construct smooth convex cutoff regions and thin-annulus cutoffs to derive a nonlinear scale iteration inequality. Combining this inequality with the preliminary bound from Section~\ref{sec:local}, we obtain a refined scale-normalized $\ell^p$ upper bound in Proposition~\ref{prop:mass}, whose right-hand side vanishes as $p\downarrow \PS$. As a consequence, we also recover the Serrin-range nonexistence result of Gu, Huang and Sun \cite{GHS} on $\Z^d$ in Corollary~\ref{cor:serrin}. In Section~\ref{sec:heat}, we collect the required discrete heat-kernel estimates and apply the heat semigroup at an intrinsic time to establish the matching scale-normalized $\ell^p$ lower bound in Proposition~\ref{prop:intrinsic}, which together with Proposition~\ref{prop:mass} yields the necessary condition in Corollary~\ref{cor:general}. Finally, in Section~\ref{sec:comparison}, we analyze the equation \eqref{eq:threshold}, establish the existence, uniqueness, and large-dimension asymptotics of its root $c_d$, and complete the proof of Theorem~\ref{thm:general}.

\section{Preliminaries}\label{sec:prelim}
Let $d\geq3$ be an integer, and denote by $e_1,\dots,e_d\in\Z^d$ the standard coordinate basis vectors of $\R^d$. For $x=(x_1,\dots,x_d)$ and $y=(y_1,\dots,y_d)$ in $\R^d$, we write
\[
 \norm{x}_1=\sum_{i=1}^d |x_i|,\qquad
 \norm{x}_\infty=\max_{1\leq i\leq d}|x_i|,\qquad
 |x|=\left(\sum_{i=1}^d x_i^2\right)^{1/2},\qquad
 x\cdot y=\sum_{i=1}^d x_i y_i.
\]
We view $\Z^d$ as the $d$-dimensional integer lattice graph with the nearest-neighbor graph structure and the counting measure: two vertices $x,y\in\Z^d$ are adjacent, written $x\sim y$, if $\norm{x-y}_1=1$, or equivalently if $y=x\pm e_i$ for some $i\in\{1,\dots,d\}$. Thus $\Z^d$ is connected and every vertex has degree $2d$. For a subset $A\subset\Z^d$, $|A|$ denotes its cardinality, while for a measurable subset $A\subset\R^d$,
$|A|$ denotes its Lebesgue measure whenever the context
is clear. For a function $f:\Z^d\to\R$, we write $\operatorname{supp}(f)=\{x\in\Z^d:f(x)\neq0\}$ for its support, $\norm{f}_\infty=\sup_{x\in\Z^d}|f(x)|$, and $\ell^q(\Z^d)$, for $1\leq q\leq\infty$, for the standard sequence spaces on $\Z^d$ with respect to the counting measure. Throughout, $\sum_x$ denotes summation over all $x\in\Z^d$. For $z\in\Z^d$ and an integer $R\geq1$, the lattice cube of radius $R$ centered at $z$ is
\[
 Q_R(z)=\{x\in\Z^d:\norm{x-z}_\infty\leq R\}.
\]

The unnormalized graph Laplacian acting on $f:\Z^d\to\R$ is defined by
\[
 \Delta f(x)=\sum_{y\sim x}\bigl(f(y)-f(x)\bigr)
 =\sum_{i=1}^d\bigl(f(x+e_i)+f(x-e_i)-2f(x)\bigr).
\]
For functions $f,g:\Z^d\to\R$ such that one factor has finite support, discrete summation by parts gives
\begin{equation}\label{eq:ibp}
 \sum_x f(x)(-\Delta g)(x)
 =\sum_{i=1}^d\sum_x\bigl(f(x+e_i)-f(x)\bigr)\bigl(g(x+e_i)-g(x)\bigr)
 =\sum_x(-\Delta f)(x)g(x).
\end{equation}

We now record two elementary properties of nonnegative entire solutions of \eqref{eq:LE}. For a nonnegative solution $u$ of \eqref{eq:LE}, set
$M=\norm{u}_\infty$. If $u(x)=0$ at some $x\in\Z^d$, then \eqref{eq:LE} gives $\sum_{y\sim x}u(y)=2du(x)-u(x)^p=0$, so $u(y)=0$ for every neighbor $y\sim x$, and by connectedness $u\equiv0$. Thus every nontrivial nonnegative solution satisfies $u>0$ on $\Z^d$, and the identity $u(x)^p=2du(x)-\sum_{y\sim x}u(y)$ implies
\begin{equation}\label{eq:pointwise}
 0<u(x)^{p-1}\leq2d,\qquad 0< M=\norm{u}_\infty<\infty.
\end{equation}
In particular, $u(y)\leq2du(x)$ whenever $y\sim x$.

Finally, for arbitrary $p>1$, recall the scaling exponent
\begin{equation}\label{eq:beta}
 \beta=d-\frac{2p}{p-1}.
\end{equation}
For $p\geq\PS$ we have $\beta\geq0$. When $p=1+\frac{2+c}{d-2}$, a direct calculation gives
\[
 (p-1)\beta=(d-2)p-d=c,\qquad \beta=\frac{c(d-2)}{2+c}.
\]

\section{A local \texorpdfstring{$\ell^p$}{lp} upper bound}\label{sec:local}
In this section we derive a universal upper bound for the local $\ell^p$ sum $\sum_{x\in Q_R(z)}u(x)^p$ on arbitrary lattice cubes by testing \eqref{eq:LE} against a discrete Dirichlet eigenfunction on $Q_{2R}(z)$.

\begin{lemma}\label{lem:local}
 For every nonnegative solution of \eqref{eq:LE}, every $z\in\Z^d$ and every integer $R\geq1$,
 \begin{equation}\label{eq:cubemass}
  \sum_{x\in Q_R(z)}u(x)^p\leq 2^{d/2}5^d d^{p/(p-1)}R^\beta.
 \end{equation}
 In particular, when $p\geq\PS$, the coefficient can be replaced by $5^d(2d)^{d/2}$.
\end{lemma}
\begin{proof}
 By translation assume $z=0$. Define on $Q_{2R}(0)$
 \[
 \phi_R(x)=\prod_{i=1}^d\cos\left(\frac{\pi x_i}{4R+2}\right),
 \]
 and extend it by zero outside this cube. Put $\theta=\pi/(4R+2)$. By the cosine addition formula,
 \[
 \cos\bigl(\theta(k+1)\bigr)+\cos\bigl(\theta(k-1)\bigr)-2\cos(\theta k)
 =-2(1-\cos\theta)\cos(\theta k)
 \qquad\text{for all }k\in\Z.
 \]
 For every $x\in Q_{2R}(0)$ and every $i\in\{1,\dots,d\}$, we have $|\theta x_i|\leq\frac{2R\pi}{4R+2}<\frac{\pi}{2}$, so $\cos(\theta x_i)>0$, and hence $\phi_R(x)\geq 0$ for all $x\in\Z^d$. Moreover, for any $x\in Q_{2R}(0)$ and $i\in\{1,\dots,d\}$, the product formula
 \[
  \phi_R(x\pm e_i)=\cos\bigl(\theta(x_i\pm 1)\bigr)\prod_{j\neq i}\cos(\theta x_j)
 \]
 holds not only when $x\pm e_i\in Q_{2R}(0)$, but also when $x\pm e_i\notin Q_{2R}(0)$, since in the latter case $x_i\pm 1=\pm(2R+1)$ and both sides vanish by $\cos\bigl(\pm\theta(2R+1)\bigr)=\cos(\pm\pi/2)=0$. Summing the cosine identity above over $i=1,\dots,d$ gives, for every $x\in Q_{2R}(0)$,
 \begin{align*}
  -\Delta\phi_R(x)
  &=-\sum_{i=1}^d\bigl(\phi_R(x+e_i)+\phi_R(x-e_i)-2\phi_R(x)\bigr)\\
  &=-\sum_{i=1}^d\bigl(\cos(\theta(x_i+1))+\cos(\theta(x_i-1))-2\cos(\theta x_i)\bigr)\prod_{j\neq i}\cos(\theta x_j)\\
  &=\sum_{i=1}^d 2(1-\cos\theta)\cos(\theta x_i)\prod_{j\neq i}\cos(\theta x_j)\\
  &=2d(1-\cos\theta)\phi_R(x)=\lambda_R\phi_R(x),
 \end{align*}
 where, using $1-\cos\theta=2\sin^2(\theta/2)\leq\theta^2/2$ and $\pi^2<16$,
 \[
  \lambda_R
  =2d(1-\cos\theta)
  =4d\sin^2\frac{\theta}{2}
  \leq d\theta^2
  =d\left(\frac{\pi}{4R+2}\right)^2
  <\frac{\pi^2}{16}dR^{-2}
  <dR^{-2}.
 \]
 For $x\notin Q_{2R}(0)$, we have $\phi_R(x)=0$ and $\phi_R\geq 0$ on $\Z^d$, so
 \[
  -\Delta\phi_R(x)
  =2d\phi_R(x)-\sum_{y\sim x}\phi_R(y)
  =-\sum_{y\sim x}\phi_R(y)
  \leq 0
  =\lambda_R\phi_R(x).
 \]
 Thus $-\Delta\phi_R(x)\leq\lambda_R\phi_R(x)$ for all $x\in\Z^d$. Since $\phi_R$ has finite support and $u\geq 0$, $\phi_R\geq 0$, testing \eqref{eq:LE} against $\phi_R$ via \eqref{eq:ibp} and applying H\"older's inequality with conjugate exponents $p$ and $\frac{p}{p-1}$ yield
 \begin{align*}
  \sum_x u(x)^p\phi_R(x)
  &=\sum_x (-\Delta u)(x)\phi_R(x)
   =\sum_x u(x)(-\Delta\phi_R)(x)\\
  &\leq\lambda_R\sum_x u(x)\phi_R(x)
   =\lambda_R\sum_x \bigl(u(x)\phi_R(x)^{1/p}\bigr)\phi_R(x)^{(p-1)/p}\\
  &\leq\lambda_R\left(\sum_x u(x)^p\phi_R(x)\right)^{1/p}
    \left(\sum_x \phi_R(x)\right)^{(p-1)/p}.
 \end{align*}
 If $\sum_x u(x)^p\phi_R(x)=0$, the conclusion is immediate; otherwise division and exponentiation give
 \[
 \sum_x u(x)^p\phi_R(x)\leq\lambda_R^{p/(p-1)}\sum_x\phi_R(x).
 \]
 Since $\phi_R\geq2^{-d/2}$ on $Q_R(0)$ and $\sum_x\phi_R(x)\leq(4R+1)^d\leq5^dR^d$, the desired bound follows. Finally, for $p\geq\PS$, $p/(p-1)\leq d/2$.
\end{proof}

\section{Nonlinear scale iteration on thin annuli}\label{sec:mass}
For real $R\geq1$, define
\[
 S_R(x)=\sum_{i=1}^d\left(\sqrt{1+(x_i/R)^2}-1\right),
 \qquad D_R=\{x\in\Z^d:S_R(x)\leq d\},
\]
$D_R(z)=z+D_R$, and
\[
 \mathcal F_z(R)=\sum_{x\in D_R(z)}u(x)^p.
\]
We also use $S_R$ for its natural smooth extension to $\R^d$.

\begin{lemma}\label{lem:geometry}
 For $R\geq1$,
 \begin{equation}\label{eq:geometry}
 \{x\in \Z^d:\norm{x}_1\leq dR\}\subset D_R
 \subset\{x\in \Z^d:\norm{x}_1\leq\sqrt3dR\},\qquad
 |D_R|\leq\bigl(e(2\sqrt3+1)R\bigr)^d.
 \end{equation}
 Furthermore, for every $q\geq1$,
 \begin{equation}\label{eq:scalings}
 S_R(x)\geq q S_{qR}(x),\qquad
 |S_R(x\pm e_i)-S_R(x)|\leq R^{-1}.
 \end{equation}
\end{lemma}
\begin{proof}
 For $t\in\R$, the function $t\mapsto\sqrt{1+t^2}-1$ is convex, vanishes at $0$, and satisfies
 \[
 \sqrt{1+t^2}-1\leq|t|,\qquad
 \left|\frac{\dd}{\dd t}\bigl(\sqrt{1+t^2}-1\bigr)\right|\leq1,\qquad
 0<\frac{\dd^2}{\dd t^2}\bigl(\sqrt{1+t^2}-1\bigr)=(1+t^2)^{-3/2}\leq1.
 \]
 The first inclusion in \eqref{eq:geometry} follows from the first inequality. If $x\in D_R$, Jensen's inequality for $r\mapsto\sqrt{1+r^2}$ gives
 \[
 \sqrt{1+\left(\frac{\norm{x}_1}{dR}\right)^2}
 \leq\frac1d\sum_{i=1}^d\sqrt{1+(x_i/R)^2}\leq2,
 \]
 whence $\norm{x}_1\leq\sqrt3dR$. 

For each $x\in D_R$, let
\[
C_x=x+\left[-\frac12,\frac12\right]^d.
\]
Since distinct lattice points have disjoint unit cubes up to their
boundaries, the interiors of the cubes $\{C_x\}_{x\in D_R}$
are pairwise disjoint, and hence
\[
\left|\bigcup_{x\in D_R}C_x\right|=|D_R|.
\]

We first establish an $\ell^1$-bound on the points in $D_R$. Since
\[
\norm{x}_1\le \sqrt{3}\,dR,
\]
for any $y\in Q_x$, we have
$|y_i-x_i|\le 1/2$ for every $i$, and therefore
\begin{align*}
\norm{y}_1
&\le \norm{x}_1+\norm{y-x}_1\\
&=\norm{x}_1+\sum_{i=1}^d|y_i-x_i|\\
&\le \sqrt{3}\,dR+\frac d2.
\end{align*}
Thus
\[
\bigcup_{x\in D_R}C_x
\subseteq
\left\{y\in\R^d:
\norm{y}_1\le \sqrt{3}\,dR+\frac d2\right\}.
\]

We next compute the volume of an $\ell^1$-ball. For $L>0$,
let
\[
B_1(L)=
\left\{y\in\R^d:
\sum_{i=1}^d|y_i|\le L\right\}.
\]
By symmetry with respect to the coordinate hyperplanes,
its volume is $2^d$ times the volume of its intersection
with the positive orthant. Define
\[
V_d(L)=
\int_{\substack{y_i\ge0\\
y_1+\cdots+y_d\le L}} 
\,\dd y_1\cdots \,\dd y_d.
\]
We claim that
\[
V_d(L)=\frac{L^d}{d!}.
\]
Indeed, this follows by induction on $d$. The assertion is
immediate for $d=1$. Assuming it holds in dimension $d-1$,
Fubini's theorem yields
\begin{align*}
V_d(L)
&=\int_0^L V_{d-1}(L-t)\,\dd t\\
&=\frac1{(d-1)!}\int_0^L(L-t)^{d-1}\,\dd t\\
&=\frac1{(d-1)!}
\left[\frac{(L-t)^d}{-d}\right]_0^L\\
&=\frac{L^d}{d!}.
\end{align*}
Consequently,
\[
|B_1(L)|=\frac{2^dL^d}{d!}.
\]

Taking $L=\sqrt{3}\,dR+d/2$, we obtain
\begin{align*}
|D_R|
&=\left|\bigcup_{x\in D_R}C_x\right|\\
&\le \frac{2^d}{d!}
\left(\sqrt{3}\,dR+\frac d2\right)^d\\
&=\frac{2^dd^d}{d!}
\left(\sqrt{3}R+\frac12\right)^d.
\end{align*}

Finally, since $\log t$ is increasing,
\begin{align*}
\log(d!)
&=\sum_{k=1}^d\log k\\
&\ge \int_1^d\log t\,\dd t\\
&=d\log d-d+1\\
&>d\log(d/e).
\end{align*}
Exponentiating gives
\[
d!\ge \left(\frac de\right)^d.
\]
Therefore,
\begin{align*}
|D_R|
&\le
2^de^d\left(\sqrt{3}R+\frac12\right)^d\\
&=\left(2e\left(\sqrt{3}R+\frac12\right)\right)^d\\
&=\left(e(2\sqrt{3}R+1)\right)^d\\
&\le \left(e(2\sqrt{3}+1)R\right)^d,
\end{align*}
where the last inequality uses $R\ge1$. This proves \eqref{eq:geometry}.

 Finally, since $\frac{\dd^2}{\dd t^2}\bigl(\sqrt{1+t^2}-1\bigr)>0$ and $\sqrt{1+0^2}-1=0$, convexity gives
 \[
  \sqrt{1+(qt)^2}-1\geq q\bigl(\sqrt{1+t^2}-1\bigr)\qquad\text{for all }q\geq1,
 \]
 proving the first inequality in \eqref{eq:scalings}. The second follows from $\bigl|\frac{\dd}{\dd t}\bigl(\sqrt{1+t^2}-1\bigr)\bigr|\leq1$ and the mean value theorem.
\end{proof}

\begin{lemma}\label{lem:cutoff}
 For every real $R\geq1$, there exists a finitely supported function $\eta_R:\Z^d\to[0,1]$ such that $\eta_R=1$ on $D_R$ and
 \begin{equation}\label{eq:cutoff}
 |\Delta\eta_R|\leq\frac{93}{3364}dR^{-2},\qquad
 \operatorname{supp}(\Delta\eta_R)\subset D_{(1+60/d)R}\setminus D_R.
 \end{equation}
\end{lemma}
\begin{proof}
 Define $g:\R\to[0,1]$ by
 \[
 g(r)=\begin{cases}
 1,&r\leq1,\\
 1-3\left(\frac{r-1}{58}\right)^2+2\left(\frac{r-1}{58}\right)^3,&1<r<59,\\
 0,&r\geq59.
 \end{cases}
 \]
 Then $g\in C^{1,1}(\R)$, $0\leq g\leq1$. We claim that
 \[
 \norm{g'}_{L^\infty(\R)}\leq\frac{3}{116},
 \qquad
 \norm{g''}_{L^\infty(\R)}\leq\frac{6}{58^2},
\]
where $g''$ is understood in the almost-everywhere sense.
 For $1<r<59$, set
\[
s=\frac{r-1}{58}\in(0,1).
\]
Then
\[
g(r)=1-3s^2+2s^3.
\]
By the chain rule, since $ds/dr=1/58$, we obtain
\begin{align*}
g'(r)
&=(-6s+6s^2)\frac{ds}{dr}\\
&=\frac{6}{58}(s^2-s)\\
&=-\frac{6}{58}s(1-s).
\end{align*}
Since $0\leq s\leq1$, the elementary inequality
\[
s(1-s)=\frac14-\left(s-\frac12\right)^2
\leq\frac14
\]
gives
\[
|g'(r)|
\leq\frac{6}{58}\cdot\frac14
=\frac{3}{116}.
\]
Outside $(1,59)$, we have $g'(r)=0$. 
Moreover, the one-sided derivatives agree at $r=1$ and
$r=59$. Therefore,
\[
\norm{g'}_\infty\leq\frac{3}{116}.
\]

Differentiating once more, we obtain
\begin{align*}
g''(r)
&=\frac{6}{58}\frac{d}{dr}(s^2-s)\\
&=\frac{6}{58}(2s-1)\frac{ds}{dr}\\
&=\frac{6}{58^2}(2s-1)\\
&=\frac{12s-6}{58^2}.
\end{align*}
Since $s\in[0,1]$, we have
\[
-1\leq 2s-1\leq1,
\]
and hence
\[
|g''(r)|
=\frac{6}{58^2}|2s-1|
\leq\frac{6}{58^2}.
\]
Outside $(1,59)$, we have $g''(r)=0$ almost everywhere.
Consequently,
\[
\norm{g''}_\infty\leq\frac{6}{58^2}.
\]

Define
\[
 \eta_R(x)=g(S_R(x)-d).
\]
Then $\eta_R=1$ on $D_R$, and as shown below $\eta_R=0$ outside $D_{(1+60/d)R}$, so $\eta_R$ has finite support. The smooth extension of $S_R$ to $\R^d$ is
\[
S_R(x)=\sum_{j=1}^d
\left(\sqrt{1+\frac{x_j^2}{R^2}}-1\right).
\]
For each $i\in\{1,\ldots,d\}$, differentiating with respect to
$x_i$ gives
\begin{align*}
\partial_{x_i}S_R(x)
&=\frac{1}{2}
\left(1+\frac{x_i^2}{R^2}\right)^{-1/2}
\frac{2x_i}{R^2}\\
&=\frac{1}{R}
\frac{x_i/R}{\sqrt{1+(x_i/R)^2}}.
\end{align*}
Since
\[
\frac{|t|}{\sqrt{1+t^2}}\leq 1
\qquad\text{for all }t\in\mathbb R,
\]
we obtain
\[
|\partial_{x_i}S_R(x)|\leq R^{-1}.
\]

Differentiating once more, we have
\begin{align*}
\partial_{x_i}^2S_R(x)
&=\frac{1}{R^2}
\frac{d}{\,\dd t}
\left.\left(\frac{t}{\sqrt{1+t^2}}\right)
\right|_{t=x_i/R}\\
&=\frac{1}{R^2}
\left(1+\frac{x_i^2}{R^2}\right)^{-3/2}.
\end{align*}
In particular, since $(1+t^2)^{-3/2}\leq 1$, we obtain
\[
|\partial_{x_i}^2S_R(x)|\leq R^{-2}.
\]

Now recall that
\[
\eta_R(x)=g(S_R(x)-d).
\]
Since $g\in C^{1,1}(\mathbb R)$ and $S_R$ is smooth,
the chain rule gives, almost everywhere,
\[
\partial_{x_i}\eta_R(x)
=g'(S_R(x)-d)\partial_{x_i}S_R(x).
\]
Differentiating once more, we obtain
\begin{align*}
\partial_{x_i}^2\eta_R(x)
={}&g''(S_R(x)-d)
\bigl(\partial_{x_i}S_R(x)\bigr)^2\\
&+g'(S_R(x)-d)\partial_{x_i}^2S_R(x).
\end{align*}
Consequently, by the triangle inequality,
\begin{align*}
|\partial_{x_i}^2\eta_R(x)|
\leq{}&
\|g''\|_\infty
|\partial_{x_i}S_R(x)|^2\\
&+\|g'\|_\infty
|\partial_{x_i}^2S_R(x)|\\
\leq{}&
\|g''\|_\infty R^{-2}
+\|g'\|_\infty R^{-2}\\
={}&
\left(\frac{6}{58^2}+\frac{3}{116}\right)R^{-2}\\
={}&\frac{93}{3364}R^{-2}.
\end{align*}
Thus, almost everywhere in $\R^d$,
\[
|\partial_{x_i}^2\eta_R(x)|
\leq\frac{93}{3364}R^{-2}.
\]
 For a one-dimensional $C^{1,1}$ function $f$, the fundamental theorem of calculus applied twice gives
 \[
 f(t+1)-2f(t)+f(t-1)=\int_{-1}^1(1-|a|)f''(t+a)\,\dd a.
 \]
 For each $x\in\Z^d$ and $i\in\{1,\dots,d\}$, the function
$a\mapsto\eta_R(x+ae_i)$ belongs to $C^{1,1}(\R)$.
Since $a\mapsto S_R(x+ae_i)$ is strictly convex, the
exceptional levels corresponding to the two junction
points of $g$ are attained at only finitely many points.
Hence the preceding second derivative bound holds
almost everywhere along each coordinate line. Applying
the above identity gives
\[
 \left|\eta_R(x+e_i)-2\eta_R(x)+\eta_R(x-e_i)\right|
 \leq\frac{93}{3364}R^{-2}.
\]
Summing over $i=1,\dots,d$ yields the Laplacian bound
in \eqref{eq:cutoff}.

 If $x\in D_R$, then \eqref{eq:scalings} gives $S_R(x\pm e_i)\leq d+1$, so $\eta_R(x)=\eta_R(x\pm e_i)=1$ and hence $\Delta\eta_R(x)=0$. If $x\notin D_{(1+60/d)R}$, then \eqref{eq:scalings} with $q=1+60/d$ yields
 \[
 S_R(x)\geq\left(1+\frac{60}{d}\right)S_{(1+60/d)R}(x)>\left(1+\frac{60}{d}\right)d=d+60.
 \]
 Thus $S_R(x\pm e_i)>d+59$, so $\eta_R(x)=\eta_R(x\pm e_i)=0$ and hence $\Delta\eta_R(x)=0$. This proves the support assertion in \eqref{eq:cutoff}.
\end{proof}

\begin{proposition}\label{prop:mass}
 Let $p\geq\PS$. For every $z\in\Z^d$ and real $R\geq1$,
 \begin{equation}\label{eq:normalizedmass}
 \left(\frac{93}{3364}d\right)^{-p}
 \left(e(2\sqrt3+1)\left(1+\frac{60}{d}\right)\right)^{-d(p-1)}
 \bigl(R^{-\beta}\mathcal F_z(R)\bigr)^{p-1}
 \leq\left(1+\frac{60}{d}\right)^\beta-1.
 \end{equation}
 Consequently,
 \begin{equation}\label{eq:supupper}
 \left(\frac{93}{3364}d\right)^{-p}
 \left(e(2\sqrt3+1)\left(1+\frac{60}{d}\right)\right)^{-d(p-1)}
 M^{p(p-1)}
 \leq\left(1+\frac{60}{d}\right)^\beta-1.
 \end{equation}
\end{proposition}
\begin{proof}
 By translation it suffices to take $z=0$. By summation by parts \eqref{eq:ibp} and Lemma~\ref{lem:cutoff},
 \begin{align*}
 \mathcal F_0(R)&\leq\sum_x u(x)^p\eta_R(x)
 =\sum_x u(x)(-\Delta\eta_R)(x)\\
 &\leq\frac{93}{3364}dR^{-2}\sum_{x\in D_{(1+\frac{60}{d})R}\setminus D_R}u(x)\\
 &\leq\frac{93}{3364}dR^{-2}
 \Bigl(\mathcal F_0\bigl((1+\frac{60}{d})R\bigr)-\mathcal F_0(R)\Bigr)^{1/p}
 \Bigl(e(2\sqrt3+1)\bigl(1+\tfrac{60}{d}\bigr)R\Bigr)^{d(p-1)/p},
 \end{align*}
 where the last step uses H\"older's inequality and \eqref{eq:geometry}. Raising both sides to the power $p$, noting that $d(p-1)-2p=(p-1)\beta$, and rearranging gives
 \begin{equation}\label{eq:recurrence}
 \begin{aligned}
 \mathcal F_0\bigl((1+\frac{60}{d})R\bigr)
 \geq\mathcal F_0(R)
 &+\left(\frac{93}{3364}d\right)^{-p}
 \left(e(2\sqrt3+1)\left(1+\frac{60}{d}\right)\right)^{-d(p-1)}\\
 &\qquad\times R^{-(p-1)\beta}\mathcal F_0(R)^p.
 \end{aligned}
 \end{equation}
 Fix $R\geq1$, write $r_j=\bigl(1+\frac{60}{d}\bigr)^j R$, and set
 \[
 Y_j=\left(\frac{93}{3364}d\right)^{-p/(p-1)}
 \left(e(2\sqrt3+1)\left(1+\frac{60}{d}\right)\right)^{-d}
 r_j^{-\beta}\mathcal F_0(r_j).
 \]

Applying \eqref{eq:recurrence} with $r_j$ in place
of $R$, and using
\[
r_{j+1}=\left(1+\frac{60}{d}\right)r_j,
\]
we obtain
\begin{align*}
Y_{j+1}
={}&
\left(\frac{93}{3364}d\right)^{-\frac{p}{p-1}}
\left(e(2\sqrt{3}+1)
\left(1+\frac{60}{d}\right)\right)^{-d}
r_{j+1}^{-\beta}\mathcal{F}_0(r_{j+1})\\
\geq{}&
\left(1+\frac{60}{d}\right)^{-\beta}
\left(\frac{93}{3364}d\right)^{-\frac{p}{p-1}}
\left(e(2\sqrt{3}+1)
\left(1+\frac{60}{d}\right)\right)^{-d}
r_j^{-\beta}\\
&\times
\Bigg[
\mathcal{F}_0(r_j)
+\left(\frac{93}{3364}d\right)^{-p}
\left(e(2\sqrt{3}+1)
\left(1+\frac{60}{d}\right)\right)^{-d(p-1)}
r_j^{-(p-1)\beta}\mathcal{F}_0(r_j)^p
\Bigg]\\
={}&
\left(1+\frac{60}{d}\right)^{-\beta}
\Bigg[
\left(\frac{93}{3364}d\right)^{-\frac{p}{p-1}}
\left(e(2\sqrt{3}+1)
\left(1+\frac{60}{d}\right)\right)^{-d}
r_j^{-\beta}\mathcal{F}_0(r_j)\\
&\qquad+
\left(\frac{93}{3364}d\right)^{-\frac{p^2}{p-1}}
\left(e(2\sqrt{3}+1)
\left(1+\frac{60}{d}\right)\right)^{-dp}
r_j^{-p\beta}\mathcal{F}_0(r_j)^p
\Bigg]\\
={}&
\left(1+\frac{60}{d}\right)^{-\beta}
\left(Y_j+Y_j^p\right)\\
={}&
\left(1+\frac{60}{d}\right)^{-\beta}
Y_j\left(1+Y_j^{p-1}\right).
\end{align*}
Consequently,
\begin{equation}\label{eq:normalizedrecurrence}
Y_{j+1}\geq
\left(1+\frac{60}{d}\right)^{-\beta}
Y_j\left(1+Y_j^{p-1}\right).
\end{equation}
 Moreover, by \eqref{eq:geometry}, $D_{r_j}\subset Q_{\lceil\sqrt3dr_j\rceil}(0)$. Lemma~\ref{lem:local} and $\beta\geq0$ imply
 \[
  r_j^{-\beta}\mathcal F_0(r_j)\leq 5^d(2d)^{d/2}(\sqrt3d+1)^\beta
  \quad\text{for all }j,
 \]
 so the sequence $\{Y_j\}$ is bounded.

 If $Y_0^{p-1}>(1+60/d)^\beta-1$, then $Y_0>0$ and
 $\rho=(1+60/d)^{-\beta}(1+Y_0^{p-1})>1$. By induction, \eqref{eq:normalizedrecurrence} implies $Y_j\geq\rho^j Y_0$ for every $j\geq0$: if $Y_j\geq\rho^j Y_0\geq Y_0$, then
 \[
  Y_{j+1}\geq\left(1+\frac{60}{d}\right)^{-\beta}\bigl(1+Y_0^{p-1}\bigr)Y_j=\rho Y_j\geq\rho^{j+1}Y_0.
 \]
 This contradicts the boundedness of $\{Y_j\}$. Hence $Y_0^{p-1}\leq(1+60/d)^\beta-1$, which is \eqref{eq:normalizedmass}. Since $z\in D_1(z)$, taking $R=1$ and the supremum over $z$ yields \eqref{eq:supupper}.
\end{proof}

The nonexistence of nontrivial nonnegative solutions for $1<p\leq\PS$ was already established by Gu, Huang and Sun \cite{GHS} for the semilinear elliptic inequality $-\Delta u\geq u^p$ on infinite weighted graphs with Sharp volume growth condition and a suitable condition on graphs; see also \cite{CHZ}. As an immediate consequence of Lemma~\ref{lem:local} and Proposition~\ref{prop:mass}, our method reproves their result on the lattice graph $\Z^d$.

\begin{corollary}\label{cor:serrin}
 If $1<p\leq\PS$, then every nonnegative solution of \eqref{eq:LE} is zero.
\end{corollary}
\begin{proof}
 For $1<p<\PS$, we have $\beta<0$, so \eqref{eq:cubemass} gives $0\leq u(z)^p\leq\sum_{x\in Q_R(z)}u(x)^p\to0$ as $R\to\infty$ for every $z\in\Z^d$. At $p=\PS$, $\beta=0$, and \eqref{eq:supupper} forces $M=0$.
\end{proof}

\section{A heat-semigroup estimate at an intrinsic time}\label{sec:heat}
Let $P_t=e^{t\Delta}$ be the heat-semigroup on $\Z^d$ and $k_t(x,y)$ be the corresponding heat kernel. We first collect the kernel bounds needed below, including the exponential tail estimate.
\begin{lemma}\label{lem:heat}
 For every $t>0$, the heat kernel satisfies $k_t(0,x)\geq0$, $\sum_x k_t(0,x)=1$, and
 \begin{equation}\label{eq:kernelmax}
 k_t(0,x)\leq\left(\frac{\sqrt\pi}{4\sqrt t}\right)^d.
 \end{equation}
 For every $a\in\R^d$,
 \begin{equation}\label{eq:mgf}
 \sum_x k_t(0,x)e^{a\cdot x}
 =\exp\left(2t\sum_{i=1}^d(\cosh a_i-1)\right).
 \end{equation}
 If $t\geq1/18$ and $R=10\sqrt t$, then $R\geq1$ and
 \begin{equation}\label{eq:tail}
 \sum_{x\notin D_R}k_t(0,x)\leq e^{-2d}.
 \end{equation}
\end{lemma}
\begin{proof}

By Fourier inversion, we have
\[
k_t(0,x)
=
\frac{1}{(2\pi)^d}
\int_{[-\pi,\pi]^d}
\exp\left(
-2t\sum_{i=1}^d(1-\cos\theta_i)
\right)
e^{-ix\cdot\theta}\,\dd\theta.
\]

Since the heat kernel is nonnegative and
\[
\left|e^{-ix\cdot\theta}\right|=1,
\]
Fubini's theorem yields
\begin{align*}
k_t(0,x)
&\leq |k_t(0,x)|\\
&\leq
\frac{1}{(2\pi)^d}
\int_{[-\pi,\pi]^d}
\exp\left(
-2t\sum_{i=1}^d(1-\cos\theta_i)
\right)
\left|e^{-ix\cdot\theta}\right|
\,\dd\theta\\
&=
\frac{1}{(2\pi)^d}
\int_{[-\pi,\pi]^d}
\exp\left(
-2t\sum_{i=1}^d(1-\cos\theta_i)
\right)
\,\dd\theta\\
&=
\frac{1}{(2\pi)^d}
\int_{[-\pi,\pi]^d}
\prod_{i=1}^d
\exp\left(-2t(1-\cos\theta_i)\right)
\,\dd\theta\\
&=
\frac{1}{(2\pi)^d}\prod_{i=1}^d
\left(
\int_{-\pi}^{\pi}
e^{-2t(1-\cos\theta_i)}
\,\dd\theta_i
\right)\\
&=
\left(
\frac{1}{2\pi}
\int_{-\pi}^{\pi}
e^{-2t(1-\cos\theta)}
\,\dd\theta
\right)^d.
\end{align*}

Since 
\[
\sin \frac{|\theta|}{2}\geq \frac{|\theta|}{\pi},
\qquad -\pi\leq \theta\leq\pi,
\]
we have 
\[
1-\cos\theta
=2\sin^2\frac{\theta}{2}
=2\sin^2\frac{|\theta|}{2}\geq2\frac{|\theta|^2}{\pi^2}.
\]
Therefore, we have
 \[
 k_t(0,x)\leq\left(
\frac{1}{2\pi}
\int_{-\pi}^{\pi}
e^{-2t(1-\cos\theta)}
\,\dd\theta
\right)^d\leq\left(
\frac1{2\pi}\int_{\R}e^{-4t\theta^2/\pi^2}\,\dd\theta
\right)^d
 =\left(\frac{\sqrt\pi}{4\sqrt t}\right)^d.
 \]
 This proves \eqref{eq:kernelmax}.

 To justify \eqref{eq:mgf}, recall that the adjacency operator on $\Z^d$
is defined by
\[
(\mathcal Af)(x)
=
\sum_{i=1}^d
\big(f(x+e_i)+f(x-e_i)\big).
\]
Since
\[
\Delta=\mathcal A-2dI,
\]
and $\mathcal A$ is a bounded operator on
$\ell^2(\Z^d)$, we have the
operator-norm convergent expansion
\[
P_t=e^{t\Delta}
=e^{-2dt}\sum_{n=0}^{\infty}
\frac{t^n}{n!}\mathcal A^n.
\]
Let $\delta_x$ denote the Kronecker delta
function at $x$. By the definition of the
heat kernel,
\[
k_t(0,x)=(P_t\delta_x)(0).
\]
Therefore,
\begin{align*}
k_t(0,x)
&=
e^{-2dt}
\sum_{n=0}^{\infty}
\frac{t^n}{n!}
(\mathcal A^n\delta_x)(0)\\
&=
e^{-2dt}
\sum_{n=0}^{\infty}
\frac{t^n}{n!}a_n(0,x),
\end{align*}
where $a_n(0,x)$ denotes the number of $n$-step
nearest-neighbor paths from $0$ to $x$.

We first compute the exponential moment of the
$n$-step path counting function. Every such path
can be represented by a sequence
\[
(s_1,\ldots,s_n),
\qquad
s_j\in\{\pm e_1,\ldots,\pm e_d\},
\]
and its endpoint is given by
\[
x=s_1+\cdots+s_n.
\]
Consequently,
\[
e^{a\cdot x}
=
\prod_{j=1}^n e^{a\cdot s_j}.
\]

Summing over all possible $n$-step paths, we obtain
\begin{align*}
\sum_x a_n(0,x)e^{a\cdot x}
&=
\sum_{s_1,\ldots,s_n}
\prod_{j=1}^n e^{a\cdot s_j}\\
&=
\left(
\sum_{s\in\{\pm e_1,\ldots,\pm e_d\}}
e^{a\cdot s}
\right)^n\\
&=
\left(
\sum_{i=1}^d(e^{a_i}+e^{-a_i})
\right)^n\\
&=
\left(2\sum_{i=1}^d\cosh a_i\right)^n.
\end{align*}

Using Tonelli's theorem, since all terms are
nonnegative, we can interchange the summations.
It follows that
\begin{align*}
\sum_x k_t(0,x)e^{a\cdot x}
&=
e^{-2dt}
\sum_{n=0}^{\infty}\frac{t^n}{n!}
\sum_x a_n(0,x)e^{a\cdot x}\\
&=
e^{-2dt}
\sum_{n=0}^{\infty}
\frac{t^n}{n!}
\left(2\sum_{i=1}^d\cosh a_i\right)^n\\
&=
e^{-2dt}
\exp\left(2t\sum_{i=1}^d\cosh a_i\right)\\
&=
\exp\left(
2t\sum_{i=1}^d(\cosh a_i-1)
\right).
\end{align*}
This proves the desired identity.

 For $\lambda>0$,
 \[
 e^{\lambda\norm{x}_1}\leq\sum_{\epsilon\in\{-1,1\}^d}e^{\lambda\epsilon\cdot x}.
 \]
 Therefore \eqref{eq:mgf} implies
 \[
 \sum_x k_t(0,x)e^{\lambda\norm{x}_1}
 \leq2^d e^{2dt(\cosh\lambda-1)}.
 \]
 Set $\lambda=1/(3\sqrt t)$. Since $t\geq1/18$, we have $\lambda\leq\sqrt2$ and
 \[
 \cosh\lambda-1\leq\frac{\lambda^2}{2}\cosh\sqrt2\leq\frac32\lambda^2.
 \]
If $x\notin D_R$, Lemma~\ref{lem:geometry} gives $\norm{x}_1>dR$. Consequently,
 \begin{align*}
 \sum_{x\notin D_R}k_t(0,x)
 &\leq e^{-\lambda dR}\sum_x k_t(0,x)e^{\lambda\norm{x}_1}\\
 &\leq\exp\left(d\left(-\frac{10}{3}+\log2+\frac13\right)\right)
 \leq e^{-2d},
 \end{align*}
 since $\log2<1$.
\end{proof}

\begin{proposition}\label{prop:intrinsic}
 Suppose $p=1+\frac{2+c}{d-2}$ with $0\leq c\leq1/2$, and let $u\not\equiv0$ be a nonnegative solution of \eqref{eq:LE}. There exist $z\in\Z^d$ and a real radius $R_0\geq1$ such that
 \begin{equation}\label{eq:masslower}
 \bigl(R_0^{-\beta}\mathcal F_z(R_0)\bigr)^{p-1}
 \geq\left(\frac{1}{2}\left(\frac{3}{4}\right)^{p}\right)^{p-1}
 \left(\frac{4}{\sqrt\pi}\right)^{d(p-1)}
 e^{-p}10^{-c}(p-1)^{-p}.
 \end{equation}
\end{proposition}
\begin{proof}
 By \eqref{eq:pointwise}, $0<M<\infty$. Choose a vertex $z$ with $u(z)\geq3M/4$, and translate it to the origin. Set $v=u/M$. Then $0<v\leq1$, $v(0)\geq3/4$, $M^{p-1}\leq2d$, and $-\Delta v=M^{p-1}v^p$. Since $\Delta$ is bounded on $\ell^\infty$, $t\mapsto P_tv$ is differentiable on $\ell^\infty$. Because $k_t\geq0$ and $0<v^p\leq v$, we have
 \[
 \frac{\dd}{\dd t}P_tv(0)=-M^{p-1}P_t(v^p)(0)\geq-M^{p-1}P_tv(0),
 \]
 so $\frac{\dd}{\dd t}\bigl(e^{M^{p-1}t}P_tv(0)\bigr)\geq0$, and integrating from $0$ to $t$ yields
 \[
 P_tv(0)\geq e^{-M^{p-1}t}v(0)\geq\frac34e^{-M^{p-1}t}.
 \]

 Since $k_t(0,x)\geq0$ and $\sum_{x\in\Z^d}k_t(0,x)=1$,
 Jensen's inequality applied to the convex function $r\mapsto r^p$ for $p>1$ yields
 \begin{align*}
 P_t(v^p)(0)
 &=\sum_x k_t(0,x)v(x)^p\\
 &\geq\left(\sum_x k_t(0,x)v(x)\right)^p=(P_tv(0))^p.
 \end{align*}
 Combining the above estimates gives
 \begin{equation}\label{eq:jensenheat}
 P_t(v^p)(0)\geq(P_tv(0))^p\geq\left(\frac34\right)^p e^{-pM^{p-1}t}.
 \end{equation}

 Choose the intrinsic time and radius
 \begin{equation}\label{eq:longtime}
 t=\frac1{(p-1)M^{p-1}},\qquad R_0=10\sqrt t.
 \end{equation}
 For $d\geq3$ and $0\leq c\leq1/2$, we have $p=1+\frac{2+c}{d-2}\leq\frac72<4$, $d(p-1)=\frac{d(2+c)}{d-2}\leq\frac{15}{2}<9$, and $\frac{p}{p-1}\leq\frac{d}{2}$. In particular, $t\geq\frac{1}{2d(p-1)}\geq\frac{1}{15}>\frac{1}{18}$ and $R_0\geq1$. Equations \eqref{eq:tail} and \eqref{eq:jensenheat} give, using $v^p\leq1$,
 \begin{align*}
 \sum_{x\in D_{R_0}}k_t(0,x)v(x)^p
 &\geq\left(\frac34\right)^p e^{-p/(p-1)}-e^{-2d}\\
 &\geq\left(\left(\frac34\right)^p-\frac18\right)e^{-p/(p-1)}\\
 &\geq\frac12\left(\frac34\right)^p e^{-p/(p-1)}.
 \end{align*}
 For the last two inequalities, note that $e^{-2d+p/(p-1)}\leq e^{-3d/2}\leq e^{-9/2}<\frac18<\frac12(3/4)^p$, since $p<4$ and $\frac12(3/4)^4=81/512>1/8$. By \eqref{eq:kernelmax}, it follows that
 \[
 \sum_{x\in D_{R_0}}v(x)^p
 \geq\frac12\left(\frac34\right)^p e^{-p/(p-1)}\left(\frac4{\sqrt\pi}\right)^d t^{d/2}.
 \]
 Since $\frac{(p-1)(d-\beta)}{2}=p$, the choice of $t$ in \eqref{eq:longtime} gives
 \[
 M^p t^{(d-\beta)/2}
 =M^p\bigl((p-1)M^{p-1}\bigr)^{-(d-\beta)/2}
 =(p-1)^{-(d-\beta)/2},
 \]
 and therefore, with $R_0=10\sqrt t$,
 \begin{align*}
 R_0^{-\beta}\mathcal F_0(R_0)
 &=(10\sqrt t)^{-\beta}M^p\sum_{x\in D_{R_0}}v(x)^p\\
 &\geq\frac12\left(\frac34\right)^p e^{-p/(p-1)}
 \left(\frac4{\sqrt\pi}\right)^d 10^{-\beta}(p-1)^{-(d-\beta)/2}.
 \end{align*}
 Raising both sides to the power $p-1$, using $\frac{(p-1)(d-\beta)}{2}=p$ and $(p-1)\beta=c$, and translating back to $z$ yields \eqref{eq:masslower}.
\end{proof}

\begin{corollary}\label{cor:general}
 If $c\in[0,1/2]$ and \eqref{eq:LE} with $p=1+\frac{2+c}{d-2}$ admits a nontrivial nonnegative solution, then
 \begin{equation}\label{eq:necessaryG}
  \left(1+\frac{60}{d}\right)^{\frac{c(d-2)}{2+c}}-1
  \geq
  \left(\frac{3364}{93ed(p-1)}\right)^{p}
  \left(\frac{1}{2}\left(\frac{3}{4}\right)^{p}\right)^{p-1}
  \left(\frac{4}{\sqrt{\pi}\,e(2\sqrt{3}+1)(1+60/d)}\right)^{d(p-1)}
  10^{-c}.
 \end{equation}
\end{corollary}
\begin{proof}
 Let $c\in[0,1/2]$ and let $u\not\equiv0$ be a nonnegative solution of \eqref{eq:LE} with $p=1+\frac{2+c}{d-2}$. Then $p\geq\PS$ and $\beta=\frac{c(d-2)}{2+c}$. Proposition~\ref{prop:intrinsic} provides a vertex $z\in\Z^d$ and a real radius $R_0\geq1$ satisfying \eqref{eq:masslower}. Applying \eqref{eq:normalizedmass} in Proposition~\ref{prop:mass} at the same center $z$ and radius $R=R_0$, and substituting \eqref{eq:masslower}, we obtain
 \begin{align*}
  \left(1+\frac{60}{d}\right)^{\frac{c(d-2)}{2+c}}-1
  &\geq\left(\frac{93}{3364}d\right)^{-p}
       \left(e(2\sqrt3+1)\left(1+\frac{60}{d}\right)\right)^{-d(p-1)}
       \bigl(R_0^{-\beta}\mathcal F_z(R_0)\bigr)^{p-1}\\
  &\geq\left(\frac{3364}{93ed(p-1)}\right)^{p}
       \left(\frac{1}{2}\left(\frac{3}{4}\right)^{p}\right)^{p-1}
       \left(\frac{4}{\sqrt{\pi}\,e(2\sqrt{3}+1)(1+60/d)}\right)^{d(p-1)}
       10^{-c},
 \end{align*}
 which is \eqref{eq:necessaryG}.
\end{proof}

\section{Proof of Theorem~\ref{thm:general}}\label{sec:comparison}
In this final section we analyze \eqref{eq:threshold} on $[0,1/2]$, prove the existence and uniqueness of the root $c_d$, determine its large-dimension asymptotics, and complete the proof of Theorem~\ref{thm:general}. For $d\geq3$ and $c\in[0,1/2]$, with $p=1+\frac{2+c}{d-2}$, denote the left- and right-hand sides of \eqref{eq:threshold} by
\begin{align*}
 f_d(c)&=\left(1+\frac{60}{d}\right)^{\frac{c(d-2)}{2+c}}-1,\\
 g_d(c)&=\left(\frac{3364}{93ed(p-1)}\right)^{p}
         \left(\frac{1}{2}\left(\frac{3}{4}\right)^{p}\right)^{p-1}
         \left(\frac{4}{\sqrt{\pi}\,e(2\sqrt{3}+1)(1+60/d)}\right)^{d(p-1)}
         10^{-c}.
\end{align*}

\begin{lemma}\label{lem:rootG}
 For every integer $d\geq3$:
 \begin{enumerate}[label=\textup{(\roman*)}]
  \item $f_d(0)=0$, and $f_d$ is strictly increasing and strictly convex on $[0,1/2]$.
  \item $g_d$ is strictly positive and strictly decreasing on $[0,1/2]$.
  \item At $c=1/2$, $g_d(1/2)<f_d(1/2)$.
  \item Consequently, the equation $f_d(c)=g_d(c)$ admits a unique root $c_d\in(0,1/2)$, and $f_d(c)<g_d(c)$ for all $c\in[0,c_d)$.
 \end{enumerate}
\end{lemma}
\begin{proof}
 \textbf{(i)} Writing
 \[
  f_d(c)=\exp\left(\frac{c}{2+c}(d-2)\log\left(1+\frac{60}{d}\right)\right)-1,
 \]
 we have $f_d(0)=0$. Direct differentiation with respect to $c\in[0,1/2]$ yields
 \[
  f_d'(c)=\frac{2(d-2)\log(1+60/d)}{(2+c)^2}
  \left(1+\frac{60}{d}\right)^{\frac{c(d-2)}{2+c}}>0
 \]
 and
 \[
  f_d''(c)=\frac{4(d-2)\log(1+60/d)}{(2+c)^4}
  \left(1+\frac{60}{d}\right)^{\frac{c(d-2)}{2+c}}
  \left((d-2)\log\left(1+\frac{60}{d}\right)-(2+c)\right).
 \]
 By Bernoulli's inequality, for every $d\geq3$,
 \begin{equation}\label{eq:bernoulli}
  \left(1+\frac{60}{d}\right)^{d-2}\geq 1+\frac{60(d-2)}{d}\geq 21,
 \end{equation}
 so $(d-2)\log(1+60/d)\geq\log 21>3>\frac{5}{2}\geq 2+c$ for all $c\in[0,1/2]$. Hence $f_d''(c)>0$, and $f_d$ is strictly increasing and strictly convex on $[0,1/2]$.

 \textbf{(ii)} Since $(d-2)(p-1)=2+c$, we have $d(p-1)=2p+c$. Splitting the exponent $d(p-1)$ accordingly, we rewrite $g_d(c)$ as
 \begin{align*}
  g_d(c)
  &=\left(\frac{3364}{93ed(p-1)}
    \left(\frac{4}{\sqrt{\pi}\,e(2\sqrt{3}+1)(1+60/d)}\right)^2\right)^{p}\\
  &\quad\times\left(\frac{1}{2}\left(\frac{3}{4}\right)^{p}\right)^{p-1}\times
    \left(\frac{4}{10\sqrt{\pi}\,e(2\sqrt{3}+1)(1+60/d)}\right)^{c}.
 \end{align*}
 Since $\frac{3364}{93e}<16$, $\frac{4}{\sqrt{\pi}\,e(2\sqrt{3}+1)(1+60/d)}<\frac{4}{\sqrt{\pi}\,e(2\sqrt{3}+1)}<\frac{1}{4}$, and $d(p-1)=2p+c>2$, we have
 \begin{equation}\label{eq:factor-bounds}
  \begin{gathered}
   0<\frac{3364}{93ed(p-1)}
     \left(\frac{4}{\sqrt{\pi}\,e(2\sqrt{3}+1)(1+60/d)}\right)^2
    <\frac{16\cdot(1/4)^2}{2}=\frac{1}{2},\\
   0<\frac{4}{10\sqrt{\pi}\,e(2\sqrt{3}+1)(1+60/d)}<\frac{1}{40}<1.
  \end{gathered}
 \end{equation}
 Differentiating $\log g_d(c)$ with respect to $c\in[0,1/2]$ and using $\frac{\dd p}{\dd c}=\frac{1}{d-2}$ together with \eqref{eq:factor-bounds} and $p>1$, we obtain
 \begin{align*}
  \frac{g_d'(c)}{g_d(c)}
  &=\frac{1}{d-2}\Biggl(
     \log\left(\frac{3364}{93ed(p-1)}
       \left(\frac{4}{\sqrt{\pi}\,e(2\sqrt{3}+1)(1+60/d)}\right)^2\right)
     -\frac{p}{p-1}\\
  &\qquad\qquad
     +\log\left(\frac{1}{2}\left(\frac{3}{4}\right)^{p}\right)
     +(p-1)\log\frac{3}{4}
    \Biggr)
    +\log\left(\frac{4}{10\sqrt{\pi}\,e(2\sqrt{3}+1)(1+60/d)}\right)\\
  &<\frac{1}{d-2}\left(\log\frac{1}{2}-\frac{p}{p-1}\right)+\log\frac{1}{40}<0,
 \end{align*}
 so $g_d'(c)<0$ for all $c\in[0,1/2]$.

 \textbf{(iii)} For every $c\in[0,1/2]$, since $p>1$, we have
 \[
  0<\left(\frac{1}{2}\left(\frac{3}{4}\right)^{p}\right)^{p-1}<1,
  \qquad
  0<\left(\frac{4}{10\sqrt{\pi}\,e(2\sqrt{3}+1)(1+60/d)}\right)^{c}\leq 1,
 \]
 so the factorization in (ii) and \eqref{eq:factor-bounds} yield
 \[
  g_d(c)<\left(\frac{1}{2}\right)^{p}<\frac{1}{2}\qquad\text{for all }c\in[0,1/2].
 \]
 On the other hand, \eqref{eq:bernoulli} gives
 \[
  f_d(1/2)=\left(1+\frac{60}{d}\right)^{(d-2)/5}-1\geq 21^{1/5}-1>\frac{1}{2},
 \]
 since $(3/2)^5=\frac{243}{32}<21$. Consequently, $g_d(1/2)<\frac{1}{2}<f_d(1/2)$.

 \textbf{(iv)} By (i) and (ii), $(f_d-g_d)'(c)=f_d'(c)-g_d'(c)>0$ for all $c\in[0,1/2]$. Since $(f_d-g_d)(0)=-g_d(0)<0$ and $(f_d-g_d)(1/2)>0$ by (iii), the intermediate value theorem yields a unique root $c_d\in(0,1/2)$ of $f_d(c)=g_d(c)$, and $(f_d-g_d)(c)<(f_d-g_d)(c_d)=0$ for all $c\in[0,c_d)$.
\end{proof}

Now we can begin the proof of our main result.
\begin{proof}[Proof of Theorem~\ref{thm:general}]
 Let $d\geq3$ and suppose $u:\Z^d\to[0,\infty)$ solves \eqref{eq:LE} with $1<p\leq\PS+\varepsilon_d$. By Corollary~\ref{cor:serrin}, we may assume $p>\PS$. Write $p=1+\frac{2+c}{d-2}$ with $c=(d-2)(p-\PS)$. By \eqref{eq:eps} and Lemma~\ref{lem:rootG}(iv),
 \[
  0<c\leq(d-2)\varepsilon_d=\left(1-\frac{1}{d}\right)c_d<c_d<\frac12.
 \]
 If $u\not\equiv0$, Corollary~\ref{cor:general} implies $f_d(c)\geq g_d(c)$, contradicting $f_d(c)<g_d(c)$ from Lemma~\ref{lem:rootG}(iv). Thus $u\equiv0$. Moreover, $0<\varepsilon_d<\frac{1/2}{d-2}<\frac{2}{d-2}=\PC-\PS$ for every $d\geq3$.

 It remains to establish the asymptotic expansion \eqref{eq:asymp} as $d\to\infty$. Denote the left- and right-hand sides of \eqref{eq:limit} by
 \[
  f_\infty(c)=e^{\frac{60c}{2+c}}-1,\qquad
  g_\infty(c)=\frac{3364}{93e(2+c)}
  \left(\frac{4}{\sqrt{\pi}\,e(2\sqrt{3}+1)}\right)^{2+c}10^{-c}.
 \]
 As $d\to\infty$, uniformly for $c\in[0,1/2]$, we have $p-1=\frac{2+c}{d-2}=\frac{2+c}{d}+O(d^{-2})$, $p=1+O(d^{-1})$, $d(p-1)=2+c+O(d^{-1})$, and
 \[
  \frac{c(d-2)}{2+c}\log\left(1+\frac{60}{d}\right)=\frac{60c}{2+c}+O(d^{-1}),
 \]
 so
 \[
  f_d(c)=f_\infty(c)+O(d^{-1})
 \]
 uniformly on $[0,1/2]$. Similarly, uniformly on $[0,1/2]$,
 \begin{align*}
  \left(\frac{3364}{93ed(p-1)}\right)^{p}&=\frac{3364}{93e(2+c)}+O(d^{-1}),\\
  \left(\frac{1}{2}\left(\frac{3}{4}\right)^{p}\right)^{p-1}&=1+O(d^{-1}),\\
  \left(\frac{4}{\sqrt{\pi}\,e(2\sqrt{3}+1)(1+60/d)}\right)^{d(p-1)}
  &=\left(\frac{4}{\sqrt{\pi}\,e(2\sqrt{3}+1)}\right)^{2+c}+O(d^{-1}),
 \end{align*}
 and multiplying these expansions yields
 \[
  g_d(c)=g_\infty(c)+O(d^{-1})
 \]
 uniformly on $[0,1/2]$.

 We have $f_\infty(0)=0$ and
$f_\infty(1/2)=e^{12}-1>1.6\times10^5$.
Moreover, for all $c\in[0,1/2]$, 
 \[
  f_\infty'(c)=\frac{120}{(2+c)^2}e^{\frac{60c}{2+c}}\geq\frac{120}{(5/2)^2}=\frac{96}{5}>0,
 \]
 and $g_\infty(c)>0$ with
 \[
  \frac{g_\infty'(c)}{g_\infty(c)}
  =-\frac{1}{2+c}+\log\left(\frac{4}{10\sqrt{\pi}\,e(2\sqrt{3}+1)}\right)
  <-\frac{1}{2+c}+\log\frac{1}{40}<0,
 \]
 while passing to the limit $d\to\infty$ in $g_d(1/2)<\frac{1}{2}$ yields $g_\infty(1/2)\leq\frac{1}{2}<f_\infty(1/2)$. Therefore $(f_\infty-g_\infty)'(c)=f_\infty'(c)-g_\infty'(c)>\frac{96}{5}$ on $[0,1/2]$, $(f_\infty-g_\infty)(0)=-g_\infty(0)<0$, and $(f_\infty-g_\infty)(1/2)>0$, so \eqref{eq:limit} admits a unique root $c_\infty\in(0,1/2)$. Applying the mean value theorem to $f_\infty-g_\infty$ between $c_d$ and $c_\infty$ gives
 \begin{align*}
  |c_d-c_\infty|
  &\leq\frac{5}{96}\bigl|(f_\infty-g_\infty)(c_d)-(f_\infty-g_\infty)(c_\infty)\bigr|\\
  &=\frac{5}{96}\bigl|(f_\infty-g_\infty)(c_d)-(f_d-g_d)(c_d)\bigr|
  =O(d^{-1}).
 \end{align*}
 Substituting $c_d=c_\infty+O(d^{-1})$ into \eqref{eq:eps} gives
 \[
  \varepsilon_d=\left(1-\frac{1}{d}\right)\frac{c_\infty+O(d^{-1})}{d-2}
  =\frac{c_\infty}{d}+O(d^{-2}),
 \]
 completing the proof.
\end{proof}

\section*{Declaration of competing interest}
The authors declare that they have no known competing financial interests or personal relationships that could have appeared to influence the work reported in this paper.
\section*{Declaration of generative AI and AI-assisted technologies in the manuscript preparation process.}
During the preparation of this work the author used ChatGPT to suggest grammatical, stylistic, and clarity improvements to selected sentences and to assist with routine computations. After using this tool/service, the author reviewed and edited the content as needed and takes full responsibility for the content of the published article.

\providecommand{\bysame}{\leavevmode\hbox to3em{\hrulefill}\thinspace}
\providecommand{\MR}{\relax\ifhmode\unskip\space\fi MR }
\providecommand{\MRhref}[2]{%
  \href{http://www.ams.org/mathscinet-getitem?mr=#1}{#2}
}
\providecommand{\href}[2]{#2}

%\bibliographystyle{amsplain}
%\bibliography{references}

\end{document}